\documentclass[12pt,reqno]{amsart}
\usepackage[T1]{fontenc}
\usepackage{lmodern}
\usepackage{amsmath,amssymb,amsthm}
\usepackage[hmargin=1.8cm,vmargin=2.5cm]{geometry}
\usepackage{microtype}
\usepackage[hidelinks]{hyperref}
\numberwithin{equation}{section}
\newtheorem{theorem}{Theorem}[section]
\newtheorem{proposition}[theorem]{Proposition}
\newtheorem{corollary}[theorem]{Corollary}
\newtheorem{lemma}[theorem]{Lemma}
\theoremstyle{remark}
\newtheorem{remark}[theorem]{Remark}
\newtheorem{example}[theorem]{Example}
\newcommand{\T}{\mathbb T}
\newcommand{\R}{\mathbb R}
\newcommand{\C}{\mathbb C}
\newcommand{\Z}{\mathbb Z}
\newcommand{\N}{\mathbb N}
\newcommand{\Q}{\mathbb Q}
\newcommand{\ap}{\mathrm{ap}}
\newcommand{\LL}{\mathcal L}
\newcommand{\norm}[1]{\lVert#1\rVert}

\DeclareMathOperator{\ran}{ran}

\title[Spectral circles for semigroups]{Spectral circles for strongly continuous semigroups on Banach spaces}
\author{Daniel Kmita}
\address{Daniel Kmita: Departamento de Matem\'atica, Universidade Federal de Santa Catarina, Florian\'opolis, Brazil}
\email{danieljkm77@gmail.com}
\author{Carlos Lizama}
\address{Carlos Lizama: Departamento de Matem\'atica y Ciencia de la Computaci\'on, Universidad de Santiago de Chile, Santiago, Chile}
\email{carlos.lizama@usach.cl}
\thanks{Corresponding author: Carlos Lizama}
\thanks{Carlos Lizama acknowledges support from ANID--FONDECYT, Chile, grant no.\ 1260057. Daniel Kmita acknowledges support by the Coordena\c{c}\~ao de Aperfei\c{c}oamento de Pessoal de N\'ivel Superior - Brasil (CAPES) - Finance Code 001.}

\date{}
\hypersetup{
 pdfauthor={Daniel Kmita and Carlos Lizama},
 pdftitle={Spectral circles for strongly continuous semigroups on Banach spaces},
 pdfsubject={Spectral theory of strongly continuous semigroups},
 pdfkeywords={spectral mapping, circles conjecture, Banach space, approximate point spectrum, periodic representation}
}

\begin{document}

\begin{abstract}
We prove the circles conjecture for strongly continuous semigroups on complex Banach spaces, extending a theorem of Herbst for Hilbert spaces. Suppose that at some time $t_0>0$ the operator $T(t_0)$ has a nonzero spectral value $\mu$ outside $e^{t_0\sigma(A)}$, where $A$ is the generator. For almost every $t>0$, we construct approximate eigenvectors of $T(t)$ for every point on the circle of radius $|\mu|^{t/t_0}$. The proof uses a periodic group acting on classes of approximate eigenvectors at time $t_0$. For a bounded semigroup whose generator spectrum is disjoint from the imaginary axis, exponential stability is equivalent to $1$ lying outside the approximate point spectrum of $T(t)$ on a set of times of positive measure. A diagonal contraction semigroup shows that the times at which the spectrum fails to contain the whole unit circle can have Hausdorff dimension one.
\end{abstract}

\maketitle

\section{Introduction}
For a complex matrix $A$, the eigenvalues of $e^{tA}$ are exactly the numbers $e^{t\lambda}$ with $\lambda\in\sigma(A)$. In infinite dimensions even the closure of this exponential image can miss nonzero spectral values of the semigroup, as Zabczyk showed by a direct sum construction~\cite{Zabczyk}. Greiner, Voigt and Wolff~\cite[Example~4.2]{GVW} showed that the exponential image can even miss an entire disk. They constructed a semigroup whose generator has empty spectrum and whose spectrum at every positive time is the closed unit disk. If one such additional spectral value is known at time $t_0$, what does it tell us about the spectrum at other times?

Herbst answered this question for strongly continuous semigroups on Hilbert spaces, first in his work on tensor products~\cite[Theorem 2.2, p.63]{Herbst82} and then in his study of the semigroup spectrum~\cite[p.~89]{Herbst}. To state his result, let $A$ be the generator of a strongly continuous semigroup $(T(t))_{t\geq0}$. The spectral inclusion theorem~\cite[Theorem~IV.3.6]{EN} gives
\begin{equation}\label{eq:inclusion}
 e^{t\sigma(A)}\subseteq\sigma(T(t))\setminus\{0\},\qquad t>0.
\end{equation}
Suppose that $0\ne\mu\in\sigma(T(t_0))$ lies outside $e^{t_0\sigma(A)}$. Its modulus determines a real number $a$ by $|\mu|=e^{at_0}$. Herbst proved that, for almost every $t>0$, the spectrum of $T(t)$ contains the entire circle of radius $e^{at}$.

In 1989 Wrobel~\cite[Theorem~4.1]{Wrobel} obtained the same conclusion on Banach spaces under an additional assumption. He required the resolvent of $A$ to be unbounded on the set of logarithms $\{w\in\C:e^{t_0w}=\mu\}$. On Hilbert spaces this unboundedness already follows from the fixed-time resolvent criterion of Pr\"uss~\cite[Theorem~3]{Pruss}, extending Gearhart's work on contractions~\cite{Gearhart}. The corresponding Banach space criterion involves Fourier multipliers~\cite[Theorem~2]{LMS}. In the disk example above, the resolvent is bounded on each vertical line, including the line containing all the logarithms of $\mu$. Wrobel asked whether $\mu$ alone still forces the circle on a Banach space~\cite[p.~215]{Wrobel}. Chill, Seifert and Tomilov~\cite[Section~2(a)]{CST} recorded this question in 2020 as the open \emph{circles conjecture}.

We resolve the conjecture by constructing approximate eigenvectors for the points on the circle. We write $\T=\{z\in\C:|z|=1\}$. For a bounded operator $L$, the approximate point spectrum $\sigma_{\ap}(L)$ consists of the $z$ for which $(L-zI)x_n\to0$ along a sequence of unit vectors.

\begin{theorem}\label{thm:main}
Let $(T(t))_{t\geq0}$ be a strongly continuous semigroup on a complex Banach space $X$, with generator $A$. Suppose that $t_0>0$ and
\begin{equation}\label{eq:defect}
 \mu\in\sigma(T(t_0))\setminus\bigl(e^{t_0\sigma(A)}\cup\{0\}\bigr).
\end{equation}
Set $a=t_0^{-1}\log|\mu|$. There is a Lebesgue null $F_\sigma$ set $N\subset(0,\infty)$ such that
\begin{equation}\label{eq:main}
 e^{at}\T\subseteq\sigma_{\ap}(T(t))\qquad(t>0,\ t\notin N).
\end{equation}
\end{theorem}

For each fixed pair $(t_0,\mu)$, the proof gives more information about the vectors that produce the circle. At almost every time $t$, for each $z\in e^{at}\T$ we obtain one sequence of unit vectors $(x_n)$ satisfying both $(T(t_0)-\mu I)x_n\to0$ and $(T(t)-zI)x_n\to0$. For the circle inclusions themselves, Corollary~\ref{cor:common} gives a single exceptional set valid for all such pairs. The same vectors also give eigenvectors in the critical quotient of Nagel and Poland~\cite{NP}, as shown in Remark~\ref{rem:critical}. This connects the theorem with the work of Blake, Brendle and Nagel~\cite[Theorem~6 and Problem~12]{BBN}, who obtained circles in the critical spectrum from the behavior of the generator at high frequencies.

How many times can actually be exceptional? For a class of hyperbolic problems, Koch and Tataru~\cite[Theorem~3]{KT} proved rotational symmetry of the essential spectrum outside an at most countable set of times. In discussing their result and Wrobel's criterion, Chill, Seifert and Tomilov~\cite[Section~2(a)]{CST} suggested that countably many exceptions might suffice in the abstract setting as well. In Example~\ref{ex:damped} we construct a diagonal contraction semigroup for which the set of times when even the ordinary spectrum fails to contain the unit circle has Hausdorff dimension one. Example~\ref{ex:blocks} gives the same dimension for a spectral value outside the closure of the exponential image.

The circle theorem has a consequence for exponential stability. Suppose that the semigroup is bounded and the imaginary axis lies in the resolvent set of its generator. If the semigroup fails to be exponentially stable, the whole unit circle lies in $\sigma_{\ap}(T(t))$ for almost every $t>0$. Exponential stability can therefore be detected by testing whether $1$ lies outside $\sigma_{\ap}(T(t))$ on a set of times of positive measure. By Pr\"uss's theorem on periodic solvability, the same criterion can be expressed in terms of the periods $t$ for which $u'=Au+f$, $u(0)=u(t)$, has a unique mild solution for every continuous forcing $f$ (Corollary~\ref{cor:stability}). In the diagonal example these periods form a null set of Hausdorff dimension one (Corollary~\ref{cor:periodset}).

\subsection*{Proof outline}
Choose $\lambda\in\C$ with $e^\lambda=\mu$, and rescale the semigroup by setting $U(s)=e^{-\lambda s}T(t_0s)$. Its generator is $B=t_0A-\lambda I$. The hypothesis $0\ne\mu\in\sigma(T(t_0))\setminus e^{t_0\sigma(A)}$ now reads
\[
 1\in\sigma(U(1)),\qquad 2\pi i\Z\subseteq\rho(B).
\]
Fix $\zeta\in\T$. At time $s>0$ we seek \emph{one sequence} of unit vectors $x_n$ satisfying
\[
 \underbrace{\|U(1)x_n-x_n\|\longrightarrow0}_{\text{almost fixed at time }1},
 \qquad
 \underbrace{\|U(s)x_n-\zeta x_n\|\longrightarrow0}_{\zeta\,\text{is an approximate eigenvalue at time }s}.
\]
These two limits hold for some such sequence precisely when
\[
 g_\zeta(s):=\inf_{\|x\|=1}
 \bigl(\|U(1)x-x\|+\|U(s)x-\zeta x\|\bigr)=0.
\]

The first limit becomes an equality in $\ell^\infty(\N;X)/c_0(\N;X)$, where $[U(1)x_n]=[x_n]$. Let $Y$ be the space of these fixed classes. Lemma~\ref{lem:fourier} gives a sequence of unit vectors with $\|(I-U(1))x_n\|\to0$, so $Y$ contains a class of norm one. On $Y$ set $V(r)[x_n]=[U(r)x_n]$ for $r\ge0$. Since $V(1)=I_Y$, the operators $V(r)$ extend by periodicity to all $r\in\R$.

If $\{g_\zeta>0\}$ had positive measure, then $g_\zeta$ would be bounded below by some $c>0$ on a bounded measurable set $E$ of positive measure. For $y=[x_n]\in Y$ the first term in the definition of $g_\zeta$ tends to zero along $(x_n)$, so this lower bound passes to the quotient and gives
\[
 \|(V(s)-\zeta I)y\|\ge c\|y\|\qquad(s\in E,\ y\in Y).
\]
The character argument of Sections~\ref{sec:characters}--\ref{sec:gap} therefore gives
\[
 \bigl|\{s>0:g_\zeta(s)>0\}\bigr|>0
 \quad\Longrightarrow\quad
 \begin{gathered}
 \exists\,k\in\Z,\ \exists\,y\in Y\setminus\{0\}:\\
 V(r)y=e^{2\pi ikr}y\quad(r\in\R).
 \end{gathered}
\]
But $2\pi ik\in\rho(B)$ for every $k$, and the Fourier identity~\eqref{eq:fourieridentity} shows that any $y$ satisfying this last equation must be zero (Lemma~\ref{lem:nocharacter}). Thus $g_\zeta(s)=0$ for almost every $s>0$.

To obtain the whole circle at the \emph{same} times, we first take $\zeta$ in a countable dense subset of $\T$, then use $|g_\zeta(s)-g_\eta(s)|\le|\zeta-\eta|$ to pass to every $\zeta\in\T$. Returning to $t=t_0s$ gives
\[
 |\mu|^{t/t_0}\T\subseteq\sigma_{\ap}(T(t))
 \qquad\text{for almost every }t>0.
\]

\section{Approximate fixed vectors and the periodic representation}\label{sec:periodic}

We rescale time so that the defect occurs at time one. The logarithms of the normalized spectral point then form the lattice $2\pi i\Z$. The resolvent at these points gives a useful identity for the Fourier coefficients of semigroup orbits.

Choose $\lambda\in\C$ with $e^\lambda=\mu$, and put
\begin{equation}\label{eq:normalization}
 U(s)=e^{-\lambda s}T(t_0s)\quad(s\geq0),\qquad
 B=t_0A-\lambda I,\quad D(B)=D(A).
\end{equation}
The semigroup law and strong continuity pass from $T$ to $U$. For $s>0$,
\[
 \frac{U(s)x-x}{s}
 =t_0 e^{-\lambda s}\frac{T(t_0s)x-x}{t_0s}
   +\frac{e^{-\lambda s}-1}{s}\,x .
\]
The scalar coefficient in the first term tends to $t_0>0$, and the second term tends to $-\lambda x$. Thus the derivative at zero exists exactly for $x\in D(A)$ and equals $Bx$. Also $I-U(1)=\mu^{-1}(\mu I-T(t_0))$. For $k\in\Z$, the factorization
\[
 2\pi ikI-B=t_0\left(\frac{\lambda+2\pi ik}{t_0}I-A\right)
\]
holds on $D(A)$. If $(\lambda+2\pi ik)/t_0$ belonged to $\sigma(A)$, then $e^{\lambda+2\pi ik}=\mu$ would belong to $e^{t_0\sigma(A)}$. Hypothesis~\eqref{eq:defect} therefore gives
\begin{equation}\label{eq:normalized}
 1\in\sigma(U(1)),\qquad 2\pi i\Z\subseteq\rho(B).
\end{equation}

Put $e_k(s)=e^{2\pi iks}$ and $R(z,B)=(zI-B)^{-1}$. For each $x\in X$, continuity of $s\mapsto U(s)x$ gives $\sup_{0\leq s\leq1}\|U(s)x\|<\infty$. The uniform boundedness principle gives $M_0:=\sup_{0\leq s\leq1}\|U(s)\|<\infty$. We first use the resolvent to turn the spectral point $1$ into a sequence of approximate fixed vectors.

\begin{lemma}\label{lem:fourier}
Under~\eqref{eq:normalized}, $I-U(1)$ has dense range and fails to be bounded below. For each $k\in\Z$, the operator
\[
 Q_kx=\int_0^1 e^{-2\pi iks}U(s)x\,ds
\]
is bounded and satisfies
\begin{equation}\label{eq:fourieridentity}
 Q_k=R(2\pi ik,B)(I-U(1))=(I-U(1))R(2\pi ik,B).
\end{equation}
\end{lemma}

\begin{proof}
We derive~\eqref{eq:fourieridentity} from a periodic solution with forcing $e_k x$. The factorization through $I-U(1)$ will then give density of its range by Fourier uniqueness applied to the scalar orbits $s\mapsto x^*(U(s)x)$. The integrand defining $Q_kx$ is continuous and $\|Q_kx\|\le M_0\|x\|$. Fix $k\in\Z$ and write $R_k=R(2\pi ik,B)$. For each $x\in X$, the function $u(s)=e_k(s)R_kx$ is a classical $1$-periodic solution of $u'=Bu+e_k x$, since $(2\pi ikI-B)R_kx=x$. The periodic boundary identity of Pr\"uss~\cite[eq.~(3), p.~849]{Pruss} gives
\[
 (I-U(1))R_kx=\int_0^1 U(1-s)e_k(s)x\,ds=Q_kx,
\]
where the last equality follows by the substitution $r=1-s$. Since $U(1)$ preserves $D(B)$ and commutes with $B$ there, it also commutes with $R_k$. This proves~\eqref{eq:fourieridentity}.

Suppose $x^*\in X^*$ annihilates $\ran(I-U(1))$. For any $x\in X$, put $f_x(s)=x^*(U(s)x)$ on $[0,1]$. Bounded linear functionals commute with the Bochner integral, so~\eqref{eq:fourieridentity} gives
\[
 \int_0^1f_x(s)e^{-2\pi iks}\,ds
  =x^*(Q_kx)=x^*((I-U(1))R(2\pi ik,B)x)=0
 \qquad(k\in\Z).
\]
The exponentials $e_k$ form a complete orthonormal system in $L^2(0,1)$. Therefore $f_x=0$ almost everywhere. Its continuity gives $f_x(0)=0$, and hence $x^*(x)=0$ for each $x\in X$. Hahn--Banach now gives density of the range. This density also follows from spectral mapping for the residual spectrum~\cite[Theorem~IV.3.7]{EN}, as noted in~\cite[Remark~2.4]{LR}.

If $\|(I-U(1))x\|\ge c\|x\|$ held for some $c>0$ and all $x$, then $I-U(1)$ would be injective. If $(I-U(1))x_n$ converged, the same inequality would make $(x_n)$ Cauchy. Completeness and continuity would put the limit in $\ran(I-U(1))$. The range would thus be closed and dense, hence all of $X$. The inverse would have norm at most $1/c$, contradicting $1\in\sigma(U(1))$.
\end{proof}

We turn the approximate fixed vectors into exact fixed vectors. Set
\[
 X_\infty=\ell^\infty(\N;X)/c_0(\N;X),
\]
where $c_0(\N;X)$ is the closed subspace of sequences converging to zero in norm. For a bounded sequence $(x_n)$ write $[x_n]$ for its class. Then
\[
 \|[x_n]\|=\inf_{(z_n)\in c_0(\N;X)}\sup_n\|x_n-z_n\|
           =\limsup_{n\to\infty}\|x_n\|.
\]
Indeed, for every null sequence $(z_n)$ the inequality $|\|x_n\|-\|x_n-z_n\||\leq\|z_n\|$ gives the lower bound. Taking $z_n=x_n$ for $n\le j$ and $z_n=0$ for $n>j$ gives the upper bound $\sup_{n>j}\|x_n\|$ for every $j$.

For each $s\ge0$, the bounded operator $U(s)$ sends null sequences to null sequences. Its coordinatewise action induces $\widetilde U(s)[x_n]=[U(s)x_n]$, with $\|\widetilde U(s)\|\leq\|U(s)\|$. The semigroup law holds on representatives and thus on $X_\infty$. In particular, $\widetilde U(s)$ commutes with $\widetilde U(1)$ and preserves the closed subspace
\[
 Y=\ker(I-\widetilde U(1)).
\]
By Lemma~\ref{lem:fourier}, for each $n$ there exists a unit vector $x_n$ with $\|(I-U(1))x_n\|<1/n$. Its sequence defines $[x_n]\in Y$ with norm one.

Define $V(s)=\widetilde U(s)|_Y$ for $s\ge0$. Here $V(1)=I_Y$, so $V(s+1)=V(s)$ for $s\ge0$. For $s\in\R$ choose any nonnegative integer $j$ with $s+j\ge0$ and extend $V$ by $V(s)=V(s+j)$. Periodicity on $[0,\infty)$ makes the value independent of $j$. For $s,t\in\R$, choose shifts $j,\ell$ for $s,t$, respectively. The original semigroup law at $s+j$ and $t+\ell$ gives $V(s)V(t)=V(s+t)$, since $j+\ell$ is an admissible shift for $s+t$. Thus $V(-s)=V(s)^{-1}$, and the extension is a group representation of $\R/\Z$. Reducing $s$ modulo one gives
\begin{equation}\label{eq:uniformV}
 M:=\sup_{s\in\R}\|V(s)\|\leq M_0.
\end{equation}

\begin{lemma}\label{lem:nocharacter}
For each $k\in\Z$, the only $y\in Y$ such that $V(s)y=e_k(s)y$ for all $s\in\R$ is $y=0$.
\end{lemma}

\begin{proof}
Fix $k\in\Z$ and choose a bounded representative $(y_n)$ of $y$. Since $y\in Y$, identity~\eqref{eq:fourieridentity} forces the Fourier averages $Q_ky_n$ to tend to zero. The transformation law $V(s)y=e_k(s)y$ will show that these same averages recover $y_n$ up to an error tending to zero. Indeed, for every fixed $s\in[0,1]$, the identity in $Y$ gives
\[
 d_n(s):=\|e^{-2\pi iks}U(s)y_n-y_n\|\longrightarrow0.
\]
Each $d_n$ is continuous on $[0,1]$, and $0\le d_n(s)\le(M_0+1)\sup_j\|y_j\|$. Applying the norm estimate for the Bochner integral in $X$ and then scalar dominated convergence gives
\[
 \|Q_ky_n-y_n\|
 \le\int_0^1 d_n(s)\,ds\longrightarrow0.
\]
On the other hand, $y\in Y$ means $\|(I-U(1))y_n\|\to0$. With $k$ fixed,~\eqref{eq:fourieridentity} implies
\[
 \|Q_ky_n\|\le\|R(2\pi ik,B)\|\,\|(I-U(1))y_n\|\longrightarrow0.
\]
Combining these two bounds proves $\|y_n\|\to0$, whence $y=[y_n]=0$.
\end{proof}

\section{Characters omitting an arc}\label{sec:characters}

The periodic representation gives rise to algebraic characters of $\R/\Z$, that is, homomorphisms from $\R/\Z$ to $\T$. We identify each character with a $1$-periodic function on $\R$. To isolate a common eigenvector in Section~\ref{sec:gap}, we need a finite set of frequencies that works simultaneously for all the characters omitting the prescribed arc.

\begin{lemma}\label{lem:characters}
Let $E\subset\R$ be Lebesgue measurable, with $0<|E|<\infty$, and let $J\subseteq\T$ be a nonempty open arc. There exists a finite set $F\subset\Z$, depending only on $E$ and $J$, such that every character $\chi$ satisfying $\chi(E)\cap J=\varnothing$ equals $e_k$ for some $k\in F$.
\end{lemma}

\begin{proof}
We first seek an interval $(-\delta,\delta)$, depending only on $E$ and $J$, on which every character omitting $J$ on $E$ has nondense image. This local restriction will force each such character to be continuous. Once the character is identified with $e_k$, the same interval bounds $|k|$, since a sufficiently high frequency traverses the whole circle there.

To find $\delta$, observe that for any shifts $h_1,\ldots,h_m$, translating all of them by $s$ rotates all the values $\chi(h_j)$ by the same factor, since $\chi(s+h_j)=\chi(s)\chi(h_j)$. We therefore choose finitely many points on the circle whose every rotation meets $J$, even after small perturbations along the circle. Fix $z_0\in J$ and choose $\eta>0$ so that every point of $\T$ at distance less than $2\eta$ from $z_0$ lies in $J$. Choose an integer $m\geq 2$ with $\pi/m<\eta$, and write $\xi_j=\exp(2\pi i j/m)$ for $1\le j\le m$. For every $u\in\T$, one of the points $u\xi_j$ lies within angular distance $\pi/m$ of $z_0$, so its Euclidean distance from $z_0$ is less than $\eta$. If $w_1,\ldots,w_m\in\T$ satisfy $|w_j-\xi_j|<\eta$ for every $j$, then for each $u\in\T$ the index just chosen gives $uw_j\in\T$ and $|uw_j-z_0|\le |w_j-\xi_j|+|u\xi_j-z_0|<2\eta$. Hence $uw_j\in J$.

For this choice of $m$, we need a common $s$ such that $s+h_j\in E$ for every $j$. We obtain one whenever the shifts are sufficiently small. Write $|E|$ for the Lebesgue measure of $E$. Put $E-h=\{s:s+h\in E\}$ and let $f=\mathbf 1_E$. Since $|E|<\infty$, $f\in L^1(\R)$, and $\|f(\cdot+h)-f\|_1\to0$ as $h\to0$. Indeed, for $g\in C_c(\R)$ this convergence follows from dominated convergence on a compact interval containing the supports of $g(\cdot+h)$ for $|h|\le1$. The inequality
\[
 \|f(\cdot+h)-f\|_1\le 2\|f-g\|_1+\|g(\cdot+h)-g\|_1
\]
and the density of $C_c(\R)$ in $L^1(\R)$ give the assertion for $f$. On $E\setminus(E-h)$ the integrand $|f(s+h)-f(s)|$ equals one. We can therefore choose $\delta>0$ such that, whenever $|h|<\delta$,
\[
 |E\setminus(E-h)|\le \int_{\R}|f(s+h)-f(s)|\,ds<\frac{|E|}{2m}.
\]
For any $h_1,\ldots,h_m\in(-\delta,\delta)$ the part removed from $E$ upon intersecting with all of the translates is $\bigcup_{j=1}^m\bigl(E\setminus(E-h_j)\bigr)$. Subadditivity gives
\begin{equation}\label{eq:intersection}
 \left|E\cap\bigcap_{j=1}^m(E-h_j)\right|
 \ge |E|-\sum_{j=1}^m|E\setminus(E-h_j)|>\frac{|E|}{2}.
\end{equation}

With $\delta$ now fixed, take any character $\chi$ omitting $J$ on $E$. If $\chi((-\delta,\delta))$ were dense in $\T$, we could choose $|h_j|<\delta$ with $|\chi(h_j)-\xi_j|<\eta$ for every $j$. Choose $s$ in the intersection in~\eqref{eq:intersection}. Then $s+h_j\in E$ for all $j$. The points $\chi(h_j)$ approximate the chosen roots closely enough that their rotation by $\chi(s)$ meets $J$. This puts some $\chi(s+h_j)$ in $J$, contrary to $s+h_j\in E$ and $\chi(E)\cap J=\varnothing$. Hence
\begin{equation}\label{eq:localnondensity}
 \overline{\chi((-\delta,\delta))}\ne\T.
\end{equation}
To deduce continuity from~\eqref{eq:localnondensity}, we examine all possible limits of $\chi(h)$ as $h\to0$. They form the set $K=\bigcap_{r>0}\overline{\chi((-r,r))}$. Each $u\in K$ is a limit of values $\chi(h_n)$ along a sequence $h_n\to0$, since we may choose $|h_n|<1/n$ and $|\chi(h_n)-u|<1/n$. Conversely every such limit belongs to $K$. The set $K$ is closed and contains $1$. For $u,v\in K$, choose $h_n,h_n'\to0$ approximating $u,v$ in this way. Then $h_n-h_n'\to0$ and $\chi(h_n-h_n')\to u\overline v$, so $u\overline v\in K$. Thus $K$ is a closed subgroup, proper by~\eqref{eq:localnondensity}.

To see that $K$ is finite, consider the closed additive subgroup $H=\{x\in\R:e^{2\pi i x}\in K\}$. It contains $\Z$. If $H$ contained arbitrarily small positive elements, their integer multiples would approximate every real number, whence closedness would give $H=\R$ and $K=\T$. Thus $a=\inf(H\cap(0,\infty))>0$, and since $H$ is closed, $a\in H$. For each $x\in H$ choose $n\in\Z$ with $0\le x-na<a$. The remainder belongs to $H$, so minimality of $a$ forces $x=na$. In particular $1=da$ for an integer $d\ge1$. Hence $H=d^{-1}\Z$ and $K$ is the group of $d$th roots of unity.

Since every element of $K$ is a $d$th root of unity, $\chi(h)^d\to1$ as $h\to0$. Indeed, if these powers stayed away from $1$ along some sequence $h_n\to0$, compactness would give a subsequence with $\chi(h_n)\to u\in K$, contradicting $u^d=1$. By the character identity,
\[
 \chi(t)=\chi(t/d)^d\longrightarrow1\qquad(t\to0).
\]
This proves continuity at zero, and $\chi(s+t)=\chi(s)\chi(t)$ gives continuity everywhere.

We may now take Fourier coefficients of the continuous $1$-periodic function $\chi$. Since $|\chi|=1$, completeness of the exponentials in $L^2(0,1)$ gives an integer $k$ for which $c_k=\int_0^1\chi(s)e_{-k}(s)\,ds\ne0$. For each $t\in\R$, the change of variables $r=s+t$ and periodicity give
\[
 \chi(t)c_k=\int_0^1\chi(s+t)e_{-k}(s)\,ds
  =e_k(t)\int_t^{t+1}\chi(r)e_{-k}(r)\,dr=e_k(t)c_k .
\]
Dividing by $c_k$ yields $\chi=e_k$.

The interval chosen before fixing $\chi$ now bounds the frequency. Indeed, for $2\delta|k|>1$ the interval $k(-\delta,\delta)$ has length greater than one, hence meets every residue class modulo one. It would follow that $e_k((-\delta,\delta))=\T$, contrary to~\eqref{eq:localnondensity}. Thus we may take $F=\{k\in\Z:2\delta|k|\le1\}$.
\end{proof}

\section{A spectral gap forces a common eigenvector}\label{sec:gap}

Lemma~\ref{lem:nocharacter} excluded every nonzero vector transforming according to a continuous character in the representation constructed in Section~\ref{sec:periodic}. We now show that a spectral gap on a set of times of positive measure would force just such a vector.

\begin{proposition}\label{prop:gap}
Let $Y$ be a nonzero complex Banach space and let $V$ be a representation of $\R/\Z$ by invertible operators on $Y$. Assume that $M:=\sup_{t\in\R}\norm{V(t)}<\infty$. Suppose there are $\zeta\in\T$, $c>0$ and a Lebesgue measurable set $E\subset\R$ with $0<|E|<\infty$ such that
\begin{equation}\label{eq:gapV}
 \norm{(V(t)-\zeta I)y}\geq c\norm{y}\qquad (y\in Y,\ t\in E).
\end{equation}
Then there exist $k\in\Z$ and a nonzero $y\in Y$ such that $V(t)y=e_k(t)y$ for every $t\in\R$.
\end{proposition}

\begin{proof}
To obtain one vector for all times from the pointwise bounds in~\eqref{eq:gapV}, we evaluate the entire operator family with a common multiplicative functional. Each such functional will give a scalar character omitting the same arc on $E$. Lemma~\ref{lem:characters} will then leave only finitely many frequencies, which we can distinguish at a single rational time. On the subspace selected at that time, Gelfand's theorem will identify the action of every $V(t)$.

For this argument we need a commutative Banach algebra in which the operators $V(t)$ retain their spectra. The group law gives $V(s)V(t)=V(s+t)=V(t)V(s)$, so these operators generate a commutative unital algebra. The union of a chain of commutative unital algebras containing it is again such an algebra. By Zorn's lemma there is a maximal one, denoted by $\mathcal A\subseteq\LL(Y)$. The norm closure of $\mathcal A$ is commutative by continuity of multiplication, so maximality gives $\overline{\mathcal A}=\mathcal A$. If $S\in\mathcal A$ is invertible on $Y$, multiplying $ST=TS$ on the left and right by $S^{-1}$ gives $TS^{-1}=S^{-1}T$ for each $T\in\mathcal A$. The algebra generated by $\mathcal A$ and $S^{-1}$ is commutative, so $S^{-1}\in\mathcal A$. Applying this to $zI-S$ shows that $\sigma_{\mathcal A}(S)=\sigma_{\LL(Y)}(S)$.

Write $\Phi$ for the set of unital multiplicative linear functionals on $\mathcal A$. We recall why
\[
 \sigma_{\mathcal A}(S)=\{\varphi(S):\varphi\in\Phi\}.
\]
An invertible element has nonzero image under every $\varphi$. Conversely, if $zI-S$ is not invertible, the principal ideal it generates is proper by commutativity and is contained in a maximal ideal $\mathfrak m$. The closure of $\mathfrak m$ is an ideal and is proper. Indeed, if $\mathfrak m$ were dense, it would contain an element at distance less than $1$ from $I$, hence an invertible element. Maximality gives $\overline{\mathfrak m}=\mathfrak m$. The quotient $\mathcal A/\mathfrak m$ is a complex Banach division algebra, hence equals $\C$ under the canonical identification given by the Gelfand--Mazur theorem. The quotient map defines a $\varphi\in\Phi$ with $\varphi(S)=z$. The same maximal-ideal argument applied to the zero ideal shows that $\Phi\neq\varnothing$ because $Y\neq\{0\}$.

For each $t$, the operators $V(t)^n=V(nt)$, $n\in\Z$, have norm at most $M$. The spectral radius formula gives $r(V(t))\leq1$ and $r(V(t)^{-1})\leq1$. Invertibility and the identity $\sigma(V(t)^{-1})=\{z^{-1}:z\in\sigma(V(t))\}$ now give $\sigma(V(t))\subseteq\T$. Thus for $\varphi\in\Phi$ the function $\chi_\varphi(t)=\varphi(V(t))$ takes values in $\T$. Multiplicativity gives $\chi_\varphi(s+t)=\chi_\varphi(s)\chi_\varphi(t)$, and $V(1)=I$ gives $1$-periodicity. Hence $\chi_\varphi$ is an algebraic character of $\R/\Z$.

To show that the characters omit the same arc, we use~\eqref{eq:gapV} to bound the distance from $\zeta$ to every point of $\sigma(V(t))$ for $t\in E$. Fix such a $t$ and take $w\in\sigma(V(t))$. Approaching $w$ radially from outside $\T$ gives the approximate eigenvectors needed to test the lower bound. Let $z_j=(1+1/j)w$. Since $|w|=1$, we have $z_j\in\rho(V(t))$. Put $R_j=(z_jI-V(t))^{-1}$. The factorization
\[
 wI-V(t)=(z_jI-V(t))\bigl[I-(z_j-w)R_j\bigr]
\]
shows that $\norm{R_j}\geq1/|z_j-w|$ by the Neumann series criterion. Choose a unit vector $v_j$ with $\norm{R_jv_j}\geq\norm{R_j}/2$ and set $y_j=R_jv_j/\norm{R_jv_j}$. Then
\[
 \norm{(V(t)-wI)y_j}
 \leq |z_j-w|+\frac{1}{\norm{R_jv_j}}
 \leq 3|z_j-w|\longrightarrow0.
\]
It follows from~\eqref{eq:gapV} and $\norm{y_j}=1$ that
$c\leq\norm{(V(t)-wI)y_j}+|w-\zeta|$ for every $j$. Taking the limit and choosing $w=\chi_\varphi(t)$ gives
\begin{equation}\label{eq:charlower}
 |\chi_\varphi(t)-\zeta|\geq c\qquad (t\in E,\ \varphi\in\Phi).
\end{equation}
Choose $0<\eta<\min\{c,1\}$. The open arc $J=\{w\in\T:|w-\zeta|<\eta\}$ is disjoint from every $\chi_\varphi(E)$. Lemma~\ref{lem:characters} now provides a single finite set $F\subset\Z$ such that each $\chi_\varphi$ has the form $e_\ell$ with $\ell\in F$.

Choose $\varphi_0\in\Phi$ and $k\in F$ with $\chi_{\varphi_0}=e_k$. To find a vector in $Y$ with this frequency, first choose a single time at which all the characters $e_\ell$, $\ell\in F$, take distinct values. The time $1/q$ works for any integer $q\ge1$ with $q>\max F-\min F$, since the frequencies are then distinct modulo $q$. Let $S=V(1/q)$ and $\omega=e^{2\pi i/q}$. Then $S^q=I$. Define
\begin{equation}\label{eq:projection}
 P=\frac1q\sum_{j=0}^{q-1}\omega^{-kj}S^j\in\mathcal A.
\end{equation}
Reindexing the sum and using $S^q=I$ and $\omega^{kq}=1$ give $SP=\omega^kP$. In particular $S^jP=\omega^{kj}P$, and multiplication of~\eqref{eq:projection} by $P$ gives $P^2=P$. Also, if $Sy=\omega^k y$, each term $\omega^{-kj}S^j$ in~\eqref{eq:projection} fixes $y$, so $Py=y$. Thus $\ran P=\ker(S-\omega^k I)$. For any $\varphi\in\Phi$ with $\chi_\varphi=e_\ell$ we have $\varphi(S)=\omega^\ell$. Thus
\[
 \varphi(P)=\frac1q\sum_{j=0}^{q-1}\omega^{(\ell-k)j}
 =\begin{cases}1,&\ell=k,\\0,&\ell\neq k.\end{cases}
\]
For $\ell\neq k$ this is a geometric sum whose ratio is a nontrivial $q$th root of unity. In particular, $\varphi_0(P)=1$ implies $P\neq0$.

At time $1/q$ we have identified $\ran P$ as an eigenspace. It remains to show that $V(t)$ acts as $e_k(t)I$ on this same subspace for every $t$. Each $V(t)$ commutes with $P$ and hence preserves both summands in $Y=\ker P\oplus\ran P$. Fix $t$ and extend the normalized restriction on $\ran P$ to all of $Y$ by letting it act as the identity on $\ker P$. The resulting operator is
\[
 W_t:= I-P+e_{-k}(t)V(t)P
     = I_{\ker P}\oplus\bigl(e_{-k}(t)V(t)|_{\ran P}\bigr).
\]
If $\varphi(P)=0$, then $\varphi(W_t)=1$. If $\varphi(P)=1$, the choice of $q$ gives $\chi_\varphi=e_k$, so again $\varphi(W_t)=1$. The character description of the spectrum gives $\sigma(W_t)=\{1\}$. The restriction to $\ran P$ has inverse $e_k(t)V(-t)|_{\ran P}$.

Therefore
\[
 W_t^n=I-P+e_{-k}(nt)V(nt)P\quad(n\in\Z),\qquad
 \sup_{n\in\Z}\norm{W_t^n}\leq\norm{I-P}+M\norm P.
\]
Gelfand's theorem, in the operator form recalled by Drissi~\cite[p.~185]{Drissi}, says that an invertible operator with spectrum $\{1\}$ and uniformly bounded positive and negative powers is the identity~\cite[Satz~1]{Gelfand}. Applied to $W_t$, it gives $e_{-k}(t)V(t)P=P$. The same projection $P$ was chosen for every $t$, so every nonzero $y\in\ran P$ satisfies $V(t)y=e_k(t)y$ for all $t\in\R$.
\end{proof}

\section{The spectral circles theorem and exponential dichotomy}\label{sec:proof}

\begin{proof}[Proof of Theorem~\ref{thm:main}]
Use the normalization and the periodic representation of Section~\ref{sec:periodic}, and put $C=I-U(1)$. For a fixed phase $\zeta\in\T$ we seek unit vectors $x_n$ with $Cx_n\to0$ and $(U(s)-\zeta I)x_n\to0$. If these two conditions were incompatible on a set of times of positive measure, we would obtain a spectral gap for the representation on $Y$.

For $s>0$ define
\[
 g_\zeta(s)=\inf_{\|x\|=1}\bigl(\|Cx\|+\|(U(s)-\zeta I)x\|\bigr).
\]
For each fixed unit vector the expression in parentheses is continuous in $s$ by strong continuity of $U$. Its infimum over all such vectors is upper semicontinuous, since a strict sublevel set of the infimum is the union of the corresponding open sublevel sets. In particular, $H_\zeta=\{s>0:g_\zeta(s)>0\}$ is the union of the relatively closed sets $\{s>0:g_\zeta(s)\ge1/q\}$ over positive integers $q$. If $H_\zeta$ had positive measure, one of those sets would have positive measure in $(0,p)$ for some positive integer $p$. Calling this intersection $E$ and putting $c=1/q$, homogeneity gives
\begin{equation}\label{eq:gapU}
 \|Cx\|+\|(U(s)-\zeta I)x\|\ge c\|x\|
 \qquad (x\in X,\ s\in E).
\end{equation}

For $y=[x_n]\in Y$ we have $\|Cx_n\|\to0$. Substituting $x_n$ into~\eqref{eq:gapU} and taking the limit superior at each $s\in E$ gives
\[
 \|(V(s)-\zeta I)y\|
 =\limsup_{n\to\infty}\|(U(s)-\zeta I)x_n\|
 \ge c\limsup_{n\to\infty}\|x_n\|=c\|y\|.
\]
Since $0<|E|<\infty$, Proposition~\ref{prop:gap} would produce a nonzero $y\in Y$ and $k\in\Z$ with $V(r)y=e_k(r)y$ for every $r\in\R$. Lemma~\ref{lem:nocharacter} excludes such a vector. Thus $H_\zeta$ is null.

To choose the same times for every phase, let $D=\{e^{2\pi i r}:r\in\Q\}$ and $H=\bigcup_{\zeta\in D} H_\zeta$. This countable union is a null $F_\sigma$ set in $(0,\infty)$. Indeed, $H$ is a countable union of relatively closed null sets, each with empty interior, so $H$ is also meagre. For fixed $s>0$ the triangle inequality on unit vectors gives
\[
 |g_\zeta(s)-g_w(s)|\le|\zeta-w|\qquad(\zeta,w\in\T).
\]
Consequently, for $s\notin H$, $s>0$, vanishing of $g_\zeta(s)$ on $D$ implies its vanishing on all of $\T$. Fix any such $s$ and $w\in\T$. Choosing unit vectors $x_n$ for which the sum defining $g_w(s)$ is less than $1/n$ gives
\[
 Cx_n\longrightarrow0,\qquad (U(s)-wI)x_n\longrightarrow0.
\]
In particular, $w\in\sigma_{\ap}(U(s))$.

Finally set $t=t_0s$. The identity
\[
 T(t)-e^{\lambda s}wI=e^{\lambda s}(U(s)-wI)
\]
shows that the same sequence consists of approximate eigenvectors for $T(t)$ at $e^{\lambda s}w$. As $w$ varies in $\T$, $e^{\lambda s}w$ describes the entire circle of radius $|\mu|^s=e^{at}$. Dilation by $t_0>0$ preserves null sets, relative closedness and empty interior. Thus $N=t_0H$ is null, meagre and of type $F_\sigma$ in $(0,\infty)$, and~\eqref{eq:main} follows.
\end{proof}

To choose the exceptional set simultaneously for all spectral defects of $T$, collect the rates they determine in the set
\[
 D_T=\left\{\frac{\log|\mu|}{s}: s>0,\ 
 \mu\in\sigma(T(s))\setminus\bigl(e^{s\sigma(A)}\cup\{0\}\bigr)\right\}.
\]
\begin{corollary}\label{cor:common}
There is a null, meagre $F_\sigma$ set $N_T\subset(0,\infty)$ such that, for every $t\in(0,\infty)\setminus N_T$,
\[
 e^{at}\T\subseteq\sigma_{\ap}(T(t))
 \qquad\text{for every }a\in\overline{D_T}.
\]
\end{corollary}
\begin{proof}
It suffices to choose exceptional sets for a countable dense family of rates because the approximate point spectrum is closed. Indeed, for $L\in\LL(X)$ and $z\in\C$, the quantity $\inf_{\|x\|=1}\|(L-zI)x\|$ is $1$-Lipschitz in $z$ by the triangle inequality. Its zero set is $\sigma_{\ap}(L)$.

If $D_T$ is empty, take $N_T=\varnothing$. Otherwise choose a countable dense subset $D_0$ of $D_T$. For each $b\in D_0$, choose a defect realizing $b$ and let $N_b$ be the exceptional set supplied by Theorem~\ref{thm:main} for that defect. Their union $N_T$ is a null $F_\sigma$ set in $(0,\infty)$. Each of its relatively closed constituents is null and therefore has empty interior, so $N_T$ is meagre. Fix $t\notin N_T$, $t>0$, and $a\in\overline{D_T}$. Choose $b_j\in D_0$ with $b_j\to a$. For any $w\in\T$, the points $e^{b_jt}w$ lie in $\sigma_{\ap}(T(t))$ and converge to $e^{at}w$. Closedness gives the inclusion.
\end{proof}

Suppose now that an entire vertical line lies in the resolvent set of the generator. Then every spectral point on the corresponding circle is a defect. This observation connects Theorem~\ref{thm:main} with exponential dichotomy. A semigroup has an exponential dichotomy if its space is the direct sum of two closed invariant subspaces, with exponential decay on the first and an extension to a group on the second that decays exponentially in negative time.

\begin{proposition}\label{prop:dichotomy}
Let $a\in\R$ and suppose that $a+i\R\subseteq\rho(A)$. Exactly one of the following alternatives holds.
\begin{enumerate}
\item[\textup{(i)}] $e^{at}\T\subseteq\rho(T(t))$ for every $t>0$.
\item[\textup{(ii)}] $e^{at}\T\subseteq\sigma_{\ap}(T(t))$ for almost every $t>0$.
\end{enumerate}
Alternative~\textup{(i)} is equivalent to an exponential dichotomy for $S_a(t)=e^{-at}T(t)$. For any fixed $\zeta\in\T$, it is also equivalent to the existence of a measurable set $E\subset(0,\infty)$ of positive measure such that $e^{at}\zeta\notin\sigma_{\ap}(T(t))$ for every $t\in E$.
\end{proposition}
\begin{proof}
If \textup{(i)} fails, choose $t_0>0$ and $\mu\in\sigma(T(t_0))$ with $|\mu|=e^{at_0}$. Every $z$ satisfying $e^{t_0z}=\mu$ has real part $a$, so all such $z$ belong to $\rho(A)$. Thus $\mu$ satisfies~\eqref{eq:defect} with $t_0^{-1}\log|\mu|=a$, and Theorem~\ref{thm:main} gives \textup{(ii)}. The alternatives are mutually exclusive since $\sigma_{\ap}(T(t))\subseteq\sigma(T(t))$.

Fix $\tau>0$. By Pr\"uss's dichotomy theorem~\cite[Theorem~4, p.~853]{Pruss}, applied to the semigroup $s\mapsto S_a(\tau s)$, the inclusion $\T\subseteq\rho(S_a(\tau))$ is equivalent to an exponential dichotomy for $S_a$, since rescaling time changes only the rates of exponential decay. Since $\sigma(S_a(\tau))=e^{-a\tau}\sigma(T(\tau))$, this proves the assertion about \textup{(i)}. Under \textup{(i)}, $e^{at}\zeta$ belongs to $\rho(T(t))$ for every $t>0$. Under \textup{(ii)}, $e^{at}\zeta$ belongs to $\sigma_{\ap}(T(t))$ for almost every $t>0$.
\end{proof}

For a bounded semigroup the same test detects exponential stability. It can also be expressed through the periodic boundary problem for the inhomogeneous evolution equation. For $f\in C([0,\tau],X)$ a mild solution satisfies
\[
 u(s)=T(s)u(0)+\int_0^sT(s-v)f(v)\,dv,\qquad 0\le s\le\tau.
\]
\begin{corollary}\label{cor:stability}
Suppose that $\sup_{t\ge0}\|T(t)\|<\infty$ and $i\R\subseteq\rho(A)$. The following assertions are equivalent.
\begin{enumerate}
\item[\textup{(i)}] $T$ is exponentially stable.
\item[\textup{(ii)}] There is a measurable set $E\subset(0,\infty)$ of positive measure such that $1\notin\sigma_{\ap}(T(\tau))$ for every $\tau\in E$.
\item[\textup{(iii)}] There is a measurable set $E\subset(0,\infty)$ of positive measure such that, for every $\tau\in E$ and every $f\in C([0,\tau],X)$, the problem
\[
 u'(s)=Au(s)+f(s),\qquad u(0)=u(\tau),
\]
has a unique mild solution on $[0,\tau]$.
\end{enumerate}
\end{corollary}
\begin{proof}
Exponential stability gives $r(T(\tau))<1$ for every $\tau>0$ by applying the spectral radius formula to $T(\tau)^n=T(n\tau)$. Conversely, under \textup{(ii)}, Proposition~\ref{prop:dichotomy} with $a=0$ and $\zeta=1$ gives $\T\subseteq\rho(T(1))$. Boundedness of the powers gives $r(T(1))\le1$. Compactness of the spectrum and its disjointness from $\T$ imply $r(T(1))<1$. Fix $q$ with $r(T(1))<q<1$. The spectral radius formula gives $\|T(1)^n\|\le Cq^n$ for some $C$ and all $n\ge0$. Writing $t=n+s$ with $0\le s<1$ and using $T(t)=T(s)T(1)^n$ gives exponential stability.

For each $\tau>0$, Pr\"uss's periodic solvability theorem~\cite[Theorem~1, p.~849]{Pruss}, applied to $s\mapsto T(\tau s)$, identifies the solvability condition in \textup{(iii)} with $1\in\rho(T(\tau))$. Indeed, $v(s)=u(\tau s)$ has forcing $g(s)=\tau f(\tau s)$ and satisfies $v(0)=v(1)$. As $f$ runs through $C([0,\tau],X)$, $g$ runs through $C([0,1],X)$. Hence \textup{(i)} implies \textup{(iii)} for every period, and \textup{(iii)} implies \textup{(ii)} on the same set $E$.
\end{proof}

At a fixed period, Latushkin and R\"abiger~\cite[Theorem~2.1 and Remark~2.2]{LR} also characterize periodic solvability by an operator-valued Fourier multiplier condition. Corollary~\ref{cor:stability} uses solvability over a set of periods to detect exponential stability. Both hypotheses on the semigroup matter. On $\C$, the bounded group $T(t)=e^{ibt}I$ with $0\ne b\in\R$ has $1\in\rho(T(t))$ outside the discrete set $\{t>0:bt\in2\pi\Z\}$, although $ib\in\sigma(A)$ and $\|T(t)\|=1$. For $T(t)=e^tI$, the generator has $i\R\subseteq\rho(A)$ and $1\in\rho(T(t))$ at every positive time, although $\|T(t)\|=e^t$. Corollary~\ref{cor:periodset} below examines the positive-measure hypothesis.

\begin{remark}[Eigenvectors in the critical quotient]\label{rem:critical}
For a bounded sequence $\mathbf x=(x_n)$ in $X$, write
\[
 d_h(\mathbf x)=\sup_n\|T(h)x_n-x_n\|,\qquad
 \mathcal C_T=\{\mathbf x\in\ell^\infty(\N;X):d_h(\mathbf x)\to0\ \text{as }h\downarrow0\}.
\]
On the critical quotient $\widehat X=\ell^\infty(\N;X)/\mathcal C_T$ of Nagel and Poland~\cite{NP}, let $\widehat T(t)$ denote the operator induced by the coordinatewise action of $T(t)$. The critical spectrum of $T(t)$ is $\sigma(\widehat T(t))$. Fix a defect $(t_0,\mu)$ as in~\eqref{eq:defect} and set $a=t_0^{-1}\log|\mu|$. For every $t>0$ outside the exceptional set constructed for this pair in the proof of Theorem~\ref{thm:main}, and every $z\in e^{at}\T$, there exists $\widehat x\ne0$ such that
\[
 \widehat T(t_0)\widehat x=\mu\widehat x,\qquad
 \widehat T(t)\widehat x=z\widehat x .
\]
\end{remark}
\begin{proof}
We show that the joint approximate eigenvectors constructed in $X$ give a nonzero class after passage to $\widehat X$. Local boundedness gives $d_h(\mathbf x)\le(1+\sup_{0\le r\le1}\|T(r)\|)\|\mathbf x\|_\infty$ for $0<h\le1$, so $\mathcal C_T$ is closed. Commutation with $T(t)$ gives invariance. If $x_n\to0$, the same bound controls the tail uniformly in $h$, and strong continuity controls the finitely many remaining coordinates. Hence $c_0(\N;X)\subseteq\mathcal C_T$. Moreover, $U(h)=e^{-\lambda h}T(t_0h)$ and $e^{-\lambda h}\to1$ give $\mathcal C_U=\mathcal C_T$.

The natural map $J:X_\infty\to\widehat X$ is injective on $Y$. Indeed, take $y=[x_n]\in Y$ with $Jy=0$. Then $(x_n)\in\mathcal C_U$, so $\|V(h)y-y\|\to0$ as $h\downarrow0$. The bound~\eqref{eq:uniformV} and $V(-h)y-y=V(-h)(y-V(h)y)$ give continuity from the left as well. The group law now gives a continuous periodic orbit. Its Fourier coefficients
\[
 y_k=\int_0^1 e_{-k}(r)V(r)y\,dr\in Y
\]
satisfy $V(s)y_k=e_k(s)y_k$ by a change of variable and periodicity. Lemma~\ref{lem:nocharacter} gives $y_k=0$ for every $k$. Applying an arbitrary functional in $Y^*$ and using scalar Fourier uniqueness shows that the continuous orbit vanishes, and in particular $y=0$.

For the given $t$ and $z$, the proof of Theorem~\ref{thm:main} supplies a unit sequence $(x_n)$ with $(T(t_0)-\mu I)x_n\to0$ and $(T(t)-zI)x_n\to0$. Its class $y$ in $X_\infty$ belongs to $Y$ and has norm one. Thus $\widehat x=Jy$ is nonzero. Both residual sequences belong to $c_0(\N;X)\subseteq\mathcal C_T$, which yields the two eigenvalue equations.
\end{proof}

\section{The size of the exceptional set}\label{sec:example}

For a diagonal group, the question at a fixed time reduces to finding the limit points of a sequence on the unit circle. We record the operator calculation to make explicit the passage from these scalar limits to the approximate point spectrum.

Let $b_n$ be a strictly increasing sequence of positive integers and set $\omega_n=2\pi b_n+1/n$. On the standard orthonormal basis $(u_n)$ of $\ell^2(\N)$, put $T(t)u_n=e^{it\omega_n}u_n$ for $t\in\R$. The diagonal factors have modulus one and satisfy the group law. For $x=(x_n)\in\ell^2$, the series
\[
 \|T(h)x-x\|^2=\sum_{n\ge1}|e^{ih\omega_n}-1|^2|x_n|^2
\]
tends to zero as $h\to0$ by dominated convergence, with summable majorant $4|x_n|^2$. Thus $T$ is a strongly continuous unitary group. Its generator is
\[
 Ax=(i\omega_nx_n)_{n\ge1},\qquad D(A)=\{x\in\ell^2:(\omega_n x_n)_{n\ge1}\in\ell^2\}.
\]
Indeed, convergence of the difference quotients in $\ell^2$ forces their coordinate limits $i\omega_n x_n$ to form an $\ell^2$ sequence. Conversely, on the stated domain the bound $|(e^{ih\omega_n}-1)/h|\le |\omega_n|$ gives convergence in $\ell^2$ by dominated convergence.

Every $i\omega_n$ is an eigenvalue. If $z$ differs from every $i\omega_n$, then $\delta=\inf_n|z-i\omega_n|>0$ because $\omega_n\to\infty$. The diagonal multiplier $(z-i\omega_n)^{-1}$ is bounded by $1/\delta$ and maps $\ell^2$ into $D(A)$, since $|\omega_n|/|z-i\omega_n|\le 1+|z|/\delta$. It inverts $zI-A$. Thus $\sigma(A)=\{i\omega_n:n\ge1\}$.

For each $t$, write $z_n(t)=e^{it\omega_n}$. If $w$ lies in the closure of the set of entries, choose indices $n_j$ with $z_{n_j}(t)\to w$. Then $\|(T(t)-wI)u_{n_j}\|=|z_{n_j}(t)-w|\to0$. Outside the closure, the entries $w-z_n(t)$ are uniformly separated from zero, so their reciprocals give a bounded inverse to $wI-T(t)$. This proves
\begin{equation}\label{eq:diagspectrum}
 \sigma_{\ap}(T(t))=\sigma(T(t))=\overline{\{z_n(t):n\ge1\}}.
\end{equation}
At $t_0=1$, all choices of $b_n$ give $z_n(1)=e^{i/n}\to1$. None of these entries equals one. Hence $1\in\sigma_{\ap}(T(1))\setminus e^{\sigma(A)}$, and Theorem~\ref{thm:main} applies with $a=0$.

Chill, Seifert and Tomilov~\cite[Section~2(a)]{CST} discuss the diagonal group with entries $e^{int}$. After rescaling time, its frequencies are $2\pi n$. The perturbation $1/n$ preserves the limits of the tails at each time and produces a spectral defect at the exceptional time $t=1$.
\begin{example}\label{ex:diagonal}
For $b_n=n$, the exceptional set $\{t>0:\T\not\subseteq\sigma_{\ap}(T(t))\}$ is exactly $\Q\cap(0,\infty)$.
\end{example}
\begin{proof}
Write $z_n(t)=e^{2\pi int}e^{it/n}$. The distance between $z_n(t)$ and $e^{2\pi int}$ tends to zero for each fixed $t$. If $t$ is irrational, the closed subgroup generated by $e^{2\pi it}$ is infinite and hence equals $\T$, by the closed subgroup argument in Lemma~\ref{lem:characters}. To see that positive powers alone have dense tails, put $u=e^{2\pi it}$. Compactness gives a subsequence $u^{n_j}$ converging in $\T$ with $n_{j+1}-n_j\to\infty$, by thinning the indices if needed. Then $u^{n_{j+1}-n_j}\to1$. For every fixed $k\in\Z$, the powers $u^{n_{j+1}-n_j+k}$ tend to $u^k$ with exponents tending to infinity. Thus the closure of each tail contains $\{u^k:k\in\Z\}$ and equals $\T$. Given $w\in\T$, choose $m_j\to\infty$ with $u^{m_j}\to w$. Since $e^{it/m_j}\to1$, also $z_{m_j}(t)\to w$. Equation~\eqref{eq:diagspectrum} yields the full circle.

If $t=p/q>0$ in lowest terms, then along each residue class $n\equiv r\pmod q$ the entries converge to $e^{2\pi irp/q}$. From any subsequence of entries with indices tending to infinity one can extract a further subsequence in a fixed residue class. The only possible accumulation points are therefore these $q$ roots. Together with the entries they form a countable set, which cannot contain $\T$. This proves the assertion.
\end{proof}

For each of the next two examples, let $E_0$ denote the set of $t>0$ for which the ordinary spectrum fails to contain $\T$. The factorial frequencies produce uncountably many such times. We use a Cantor set on which the multiples $n!t$ tend uniformly to zero modulo one. Uniform convergence of integer multiples in this sense is the defining property of a Dirichlet set on the circle~\cite{Dirichlet}.

\begin{example}\label{ex:factorial}
For $b_n=n!$, the set $E_0$ of exceptional times contains a compact Cantor set of positive times. In particular the exceptional set has the cardinality of the continuum.
\end{example}

\begin{proof}
We encode the times by binary digits in a factorial expansion. Multiplication by $n!$ makes every term of index at most $n$ an integer, so a bound on the tail will give both the separation of distinct times and the convergence of their diagonal phases. For each binary sequence $(\varepsilon_j)_{j\ge3}$, set
\[
 t(\varepsilon)=1+\sum_{j=3}^{\infty}\frac{\varepsilon_j}{j!},\qquad K=\{t(\varepsilon):\varepsilon_j\in\{0,1\}\}.
\]
The series converges uniformly on the compact product space $\{0,1\}^{\{3,4,\dots\}}$, so $t$ is a continuous function of its digits. For $r\ge3$, the bound
\begin{equation}\label{eq:factorialtail}
 \sum_{j>r}\frac{r!}{j!}
 =\sum_{h\ge1}\frac{1}{(r+1)\cdots(r+h)}
 \le\sum_{h\ge1}(r+1)^{-h}=\frac1r
\end{equation}
shows that two sequences first differing at $r$ give times separated by at least $(1-1/r)/r!>0$. Thus $t$ is injective and is a homeomorphism onto its image, by compactness of the domain. In particular $K$ is a Cantor set contained in $[1,2]$.

For every $n\ge3$ and every $t=t(\varepsilon)\in K$, the contribution of the constant and the first $n$ digits to $n!t$ is an integer. The remaining digits give
\[
 \operatorname{dist}(n!t,\Z)\le\sum_{j>n}\frac{n!}{j!}\le\frac1n.
\]
Consequently $e^{2\pi i n!t}\to1$, uniformly for $t\in K$. The factor $e^{it/n}$ also tends to one uniformly there. Therefore the entries $z_n(t)=e^{2\pi i n!t}e^{it/n}$ converge to one for each $t\in K$. By~\eqref{eq:diagspectrum} the spectrum of $T(t)$ is the countable set $\{z_n(t):n\ge1\}\cup\{1\}$. Every time in $K$ is exceptional.

The set $K$ itself has a direct measure estimate. After fixing the digits through $n$, all possible remaining tails lie in an interval of length at most $1/(n\,n!)$ by~\eqref{eq:factorialtail}. The $2^{n-2}$ possible prefixes therefore cover $K$ by intervals of total length at most $2^{n-2}/(n\,n!)$, which tends to zero. For every $s>0$, the sum of the $s$th powers of the diameters of these intervals is at most $2^{n-2}(n\,n!)^{-s}$, which also tends to zero. Hence $\dim_{\mathrm H}K=0$. Theorem~\ref{thm:main} gives measure zero for the entire exceptional set. Since it contains $K$ and lies in $\R$, its cardinality is that of the continuum.
\end{proof}

The discussion in~\cite[Section~2(a), p.~4]{CST} also singles out the case where the spectral bound $s(B)=\sup\{\operatorname{Re}z:z\in\sigma(B)\}$ is not attained. Moving each factorial frequency a small distance into the left half-plane puts the imaginary axis in the resolvent set and keeps the same exceptional times in $K$.

\begin{example}\label{ex:damped}
There is a contraction semigroup $(S(t))_{t\ge0}$ on $\ell^2(\N)$ whose generator $B$ satisfies
\[
 s(B)=0,\qquad i\R\subseteq\rho(B),\qquad
 \sup_{b\in\R}\|(ibI-B)^{-1}\|=\infty .
\]
It has a spectral defect at time one, and $\sigma(S(t))\cap\T=\{1\}$ for every $t$ in the Cantor set $K$ of Example~\ref{ex:factorial}.
\end{example}

\begin{proof}
With the same orthonormal basis $(u_n)$, let $\beta_n=-1/n+2\pi i n!$ and $S(t)u_n=e^{t\beta_n}u_n$. For $t\ge0$ the diagonal entries have modulus $e^{-t/n}\le1$. They multiply according to the semigroup law, and dominated convergence against $(|x_n|^2)$ gives strong continuity for every $x\in\ell^2$. Taking coordinate difference quotients shows that $Bx=(\beta_nx_n)$ on $D(B)=\{x\in\ell^2:(\beta_nx_n)\in\ell^2\}$. Indeed, for $h>0$,
\[
 \left|\frac{e^{h\beta_n}-1}{h}\right|
 =\left|\beta_n\int_0^1e^{sh\beta_n}\,ds\right|\le|\beta_n|,
\]
which gives convergence of the difference quotients on this domain. Conversely, a limit in $\ell^2$ must have the displayed coordinates.

The numbers $\beta_n$ are eigenvalues and have no finite accumulation point. For $z$ different from every $\beta_n$, set $d_z=\inf_n|z-\beta_n|>0$. The diagonal inverse with entries $(z-\beta_n)^{-1}$ maps $\ell^2$ into $D(B)$ because $|\beta_n|/|z-\beta_n|\le1+|z|/d_z$. This proves $\sigma(B)=\{\beta_n:n\ge1\}$, so every spectral value has negative real part, $s(B)=0$ and $i\R\subseteq\rho(B)$. At $z=2\pi i n!$ the inverse sends $u_n$ to $nu_n$. Its norm is therefore at least $n$ at the $n$th of these points.

At time one the diagonal entries $e^{-1/n}$ tend to one. Thus $1\in\sigma(S(1))\setminus e^{\sigma(B)}$. For each $t\in K$ the entries $e^{-t/n}e^{2\pi i n!t}$ also tend to one by the estimate in Example~\ref{ex:factorial}. All have modulus strictly less than one since $t>0$. Their closure consists of the entries and their unique limit, and the diagonal spectrum calculation in~\eqref{eq:diagspectrum} therefore gives $\sigma(S(t))\cap\T=\{1\}$.
\end{proof}

An uncountable set of periods can satisfy the solvability condition in Corollary~\ref{cor:stability} even when exponential stability fails. For the semigroup of Example~\ref{ex:damped}, set $\widetilde T(t)=e^{i\pi t}S(t)$. Its generator is $\widetilde B=B+i\pi I$ on $D(B)$, so $i\R\subseteq\rho(\widetilde B)$. The diagonal entries give $\|\widetilde T(t)\|=\sup_{n\ge1}e^{-t/n}=1$ for every $t\ge0$, which rules out exponential stability.

For the Cantor set $K$ of Example~\ref{ex:factorial}, the estimate~\eqref{eq:factorialtail} at $r=3$ gives $1\le t\le 1+(1+1/3)/3!=11/9<2$ for every $t\in K$. Rotation of the spectrum therefore gives
\[
 \sigma(\widetilde T(t))\cap\T=\{e^{i\pi t}\},\qquad
 1\in\rho(\widetilde T(t))\qquad(t\in K).
\]
Thus, for every period $t$ in this uncountable compact set and every $f\in C([0,t],\ell^2(\N))$, the equation $u'=\widetilde B u+f$ has a unique mild solution with $u(0)=u(t)$.

\begin{remark}[Hausdorff dimension of the exceptional times]\label{rem:dimension}
For the two diagonal factorial examples, the entire set of exceptional times has Lebesgue measure zero and Hausdorff dimension one. To see this, fix $t>0$ and write $v_n=e^{2\pi i n!t}$. The diagonal entries in the two examples differ from $v_n$ by quantities tending to zero. Thus all three sequences have the same set $L_t$ of limits along subsequences with indices tending to infinity. For each $w\in L_t$, choose indices $n_j\to\infty$ with $v_{n_j}\to w$. The coordinate vectors $u_{n_j}$ are approximate eigenvectors for $w$ for both operators.

If $(n!t)$ is dense modulo one, every tail of $(v_n)$ is dense in $\T$, because removing finitely many points from a dense set in the circle leaves a dense set. Hence $L_t=\T$, and~\eqref{eq:diagspectrum} puts the full circle in both spectra. Conversely, if $(n!t)$ is not dense modulo one, an open arc is disjoint from its closure on the circle and hence from $L_t$. Inside this arc the closure of either sequence of diagonal entries can contain only individual entries, of which there are at most countably many. Neither spectrum can contain that arc. The exceptional set is therefore exactly $\{t>0:(n!t)_{n\ge1}\text{ is not dense modulo one}\}$ in both examples.

For a positive sequence $(q_n)$ with $\inf_n q_{n+1}/q_n>1$, the theorem of de Mathan and Pollington~\cite{deMathan,Pollington}, in the form recalled in~\cite[p.~309]{BBFKW}, gives Hausdorff dimension one for the set of real $t$ with $\inf_n\operatorname{dist}(q_nt,\Z)>0$. Here $q_n=n!$ and $q_{n+1}/q_n=n+1\ge2$. Since each $q_n$ is an integer, the set on $\R$ is invariant under integer translations. It is a countable union of translates of its intersection with $(0,1]$, so the set
\begin{equation}\label{eq:factorialperiods}
 F=\{t>0:\inf_{n\ge1}\operatorname{dist}(n!t,\Z)>0\}
\end{equation}
also has Hausdorff dimension one. For every $t\in F$ the phases $e^{2\pi i n!t}$ omit an arc about $1$. Thus $F$ is contained in the exceptional set, which consequently has dimension one. Its Lebesgue measure is zero by Theorem~\ref{thm:main}.
\end{remark}

\begin{corollary}\label{cor:periodset}
For the damped semigroup $S$ of Example~\ref{ex:damped}, the set of periods $t>0$ for which every $f\in C([0,t],\ell^2(\N))$ admits a unique mild solution of $u'=Bu+f$ with $u(0)=u(t)$ is exactly the set $F$ in~\eqref{eq:factorialperiods}. This set has Lebesgue measure zero and Hausdorff dimension one, while $\|S(t)\|=1$ for every $t\ge0$.
\end{corollary}

\begin{proof}
Fix $t>0$. By Pr\"uss's Theorem~1~\cite[p.~849]{Pruss}, every continuous forcing admits a unique mild solution with matching endpoints exactly when $1\in\rho(S(t))$. Put $r_n=e^{-t/n}$ and $v_n=e^{2\pi i n!t}$, so that $S(t)$ has diagonal entries $r_nv_n$. Each entry has modulus strictly less than one, and $r_n\to1$. Thus $1$ belongs to the spectrum precisely when the phases $v_n$ approach $1$ along a subsequence of increasing indices. We check this condition directly in terms of the distances of $n!t$ to $\Z$.

If $t\in F$, write $\delta_t=\inf_n\operatorname{dist}(n!t,\Z)>0$. Since $r_n\ge e^{-t}$ and $|1-v_n|=2\sin(\pi\operatorname{dist}(n!t,\Z))$, we have
\[
 |1-r_nv_n|^2=(1-r_n)^2+r_n|1-v_n|^2
 \ge 4e^{-t}\sin^2(\pi\delta_t)>0 .
\]
The reciprocals $(1-r_nv_n)^{-1}$ therefore define a bounded diagonal inverse of $I-S(t)$.

If $t\notin F$, we claim that $v_{n_j}\to1$ for some $n_j\to\infty$. If $n_0!t\in\Z$ for some $n_0$, then $n!t\in\Z$ for every $n\ge n_0$. Otherwise the distances $\operatorname{dist}(n!t,\Z)$ are positive. Their infimum is zero, whereas the minimum over each finite initial segment is positive. We can therefore choose increasing indices $n_j$ along which these distances tend to zero. In either case $r_{n_j}v_{n_j}\to1$, so the unit basis vectors $u_{n_j}$ are approximate fixed vectors of $S(t)$. Hence $1\in\sigma_{\ap}(S(t))$ and $I-S(t)$ is not invertible.

For $t\in K$ we have $\operatorname{dist}(n!t,\Z)\to0$, so the Cantor set used for the rotated semigroup is disjoint from $F$. Thus $F\subsetneq E_0$ and $K\subset E_0\setminus F$. Both $F$ and $E_0$ have Hausdorff dimension one and measure zero by Remark~\ref{rem:dimension}, whereas $\dim_{\mathrm H}K=0$ by Example~\ref{ex:factorial}. Finally, $\|S(t)\|=\sup_{n\ge1}e^{-t/n}=1$. Thus a set of periods of full Hausdorff dimension is insufficient for exponential stability in Corollary~\ref{cor:stability}.
\end{proof}

The diagonal semigroups above satisfy $\sigma(T(t))=\overline{e^{t\sigma(A)}}$ for every $t>0$. To see how large the exceptional set can be when a defect lies outside this closure, we retain the factorial frequencies and use Jordan blocks of increasing size at these frequencies. Direct sums of such blocks also occur in Zabczyk's example~\cite{Zabczyk}.

\begin{example}\label{ex:blocks}
There is a strongly continuous contraction semigroup $(T(t))_{t\ge0}$ on a Hilbert space, with generator $A$, for which
\[
 1\in\sigma_{\ap}(T(1)),\qquad \overline{e^{\sigma(A)}}=\{e^{-1}\}.
\]
The set of times $t>0$ for which $\T\not\subseteq\sigma(T(t))$ has Lebesgue measure zero and Hausdorff dimension one.
\end{example}
\begin{proof}
We choose the blocks so that all exponentiated eigenvalues at time one equal $e^{-1}$, while vectors in successively larger blocks are almost fixed. The factorial phases will then keep $1$ out of the spectrum at every time in the set $F$ of~\eqref{eq:factorialperiods}.

Let $H$ be the Hilbert direct sum of the spaces $\C^n$, $n\ge1$. On $\C^n$ let $J_n$ send the $j$th coordinate vector to the $(j+1)$st for $j<n$ and the last one to zero. Put $J=\bigoplus_n J_n$, so that $\|J\|\le1$, and set
\[
 \alpha_n=-1+2\pi i n!,\qquad A_n=\alpha_n I_n+J_n,\qquad
 T(t)=\bigoplus_{n\ge1}e^{tA_n}.
\]
Each block has norm at most $e^{-t}e^{t\|J_n\|}\le1$. The semigroup law holds on each block, and continuity on vectors with finitely many nonzero components extends to every vector by contractivity. The diagonal semigroup with blocks $e^{t\alpha_n}I_n$ has generator $A_0x=(\alpha_n x_n)_n$ on $D(A_0)=\{x\in H:(\alpha_nx_n)_n\in H\}$. Indeed, convergence of the difference quotients gives the stated coordinates, and the bound $|e^{h\alpha_n}-1|\le h|\alpha_n|$ for $h>0$ gives convergence on this domain by dominated convergence. The diagonal semigroup commutes with $e^{tJ}$, and their product is $T(t)$. Differentiating the product at zero, and conversely multiplying $T(t)$ by $e^{-tJ}$, gives $A=A_0+J$ on $D(A_0)$.

Each $\alpha_n$ is an eigenvalue of $A$. If $z$ differs from every $\alpha_n$, then $R_n=(zI_n-A_n)^{-1}$ exists for each $n$. For large $n$ we have $|z-\alpha_n|>1$ and the Neumann series gives $\|R_n\|\le(|z-\alpha_n|-1)^{-1}$. Thus $\sup_n\|R_n\|<\infty$. Since $\alpha_n R_n=(zI_n-J_n)R_n-I_n$, the operators $\alpha_nR_n$ are uniformly bounded as well. Consequently $\bigoplus_n R_n$ maps $H$ into $D(A)$ and inverts $zI-A$. Hence $\sigma(A)=\{\alpha_n:n\ge1\}$.

Write $D_t=e^{t(J-I)}$. On the $n$th block $T(t)$ acts as $e^{2\pi i n!t}D_t$. In particular, $T(1)=D_1$, whereas $e^{\alpha_n}=e^{-1}$ for every $n$. Let $u_n$ be the vector supported on the $n$th block with all its coordinates equal to $1/\sqrt n$. Then $\|u_n\|=1$ and $\|(J-I)u_n\|=1/\sqrt n$. Integrating the derivative of $D_su_n$ on $[0,1]$ and using $\|D_s\|\le1$ gives $\|(T(1)-I)u_n\|\le1/\sqrt n$. This establishes the defect at time one.

Fix $t\in F$ and set $v_n=e^{2\pi i n!t}$. By the definition of $F$, the compact set $C_t=\overline{\{v_n:n\ge1\}}$ omits $1$. The spectral mapping theorem for the exponential of the bounded operator $J-I$ gives $\sigma(D_t)=\{e^{t(w-1)}:w\in\sigma(J)\}$. Since $|w|\le1$, the only possible point of $\sigma(D_t)$ on $\T$ is $1$. Thus $I-vD_t$ is invertible for every $v\in C_t$. Continuity of inversion in operator norm and compactness of $C_t$ bound the norms of all these inverses. Each inverse commutes with every coordinate block projection. On the $n$th block we may therefore take the restriction of $(I-v_n D_t)^{-1}$. The direct sum of these restrictions is a bounded inverse of $I-T(t)$.

We have proved $1\in\rho(T(t))$ for every $t\in F$. Since $\dim_{\mathrm H} F=1$ by Remark~\ref{rem:dimension}, the full exceptional set has Hausdorff dimension one. Theorem~\ref{thm:main} applied at $t_0=1$ gives its Lebesgue nullity.
\end{proof}

\begin{remark}[A consequence for the essential spectrum]\label{rem:fredholm}
The approximate eigenvectors constructed in Theorem~\ref{thm:main} yield a stronger spectral inclusion with the same exceptional set. For each $t\notin N$, $t>0$, and $z\in e^{at}\T$, the operator $T(t)-zI$ has nonclosed range or infinite-dimensional kernel. In standard terminology, each such $z$ belongs to the \emph{upper semi-Fredholm spectrum} of $T(t)$ and hence to its Fredholm essential spectrum.

In the normalization~\eqref{eq:normalization}, put $C=I-U(1)$. The proof of Theorem~\ref{thm:main} gives unit vectors $x_n$ with $Cx_n\to0$ and $(T(t)-zI)x_n\to0$. The first condition prevents any subsequence from converging in norm. Indeed, if $Cx=0$, identity~\eqref{eq:fourieridentity} gives $Q_kx=0$ for every $k\in\Z$. For each $x^*\in X^*$ all the Fourier coefficients of the continuous function $r\mapsto x^*(U(r)x)$ on $[0,1]$ vanish. Completeness of the exponentials in $L^2(0,1)$ and continuity give $x^*(x)=0$ at $r=0$, so $x=0$. Any norm limit of a subsequence of $(x_n)$ would therefore be a unit vector in the trivial kernel of $C$.

Now set $L=T(t)-zI$. If $\ran L$ were closed, the induced bijection $X/\ker L\to\ran L$ would have a bounded inverse. Thus $\operatorname{dist}(x,\ker L)\le M\|Lx\|$ for some $M>0$ and every $x\in X$. Choose $y_n\in\ker L$ with $\|x_n-y_n\|\le M\|Lx_n\|+1/n\to0$. If $\ker L$ were also finite-dimensional, the bounded sequence $(y_n)$ would have a norm-convergent subsequence, and so would $(x_n)$. This proves the assertion.

The same conclusion holds for every $a\in\overline{D_T}$ outside the common set $N_T$ of Corollary~\ref{cor:common}, and in alternative~\textup{(ii)} of Proposition~\ref{prop:dichotomy}. For the common set, the only additional point is that the upper semi-Fredholm spectrum is closed. Indeed, if $L=T(t)-zI$ has closed range and finite-dimensional kernel $K$, choose a closed complement $M$ of $K$. The bounded inverse theorem gives $\|Lx\|\ge c\|x\|$ on $M$ for some $c>0$. For $|h|<c$ the restriction of $L-hI$ to $M$ is still bounded below and has closed image. Its full range is the sum of this image and the finite-dimensional space $(L-hI)K$, hence is closed. The quotient map onto $X/M$ is injective on $\ker(L-hI)$, so that kernel is finite-dimensional. We may therefore pass to limits of rates exactly as in Corollary~\ref{cor:common}.
\end{remark}


\begin{thebibliography}{99}

\bibitem{Dirichlet}
G.~Barbieri, D.~Dikranjan, A.~Giordano Bruno and H.~Weber,
Dirichlet sets vs characterized subgroups,
\emph{Topology Appl.} \textbf{231} (2017), 50--76.
\url{https://doi.org/10.1016/j.topol.2017.08.017}.

\bibitem{BBN}
M.~Blake, S.~Brendle and R.~Nagel,
On the structure of the critical spectrum of strongly continuous semigroups,
in \emph{Evolution Equations and Their Applications in Physical and Life Sciences}
(G.~Lumer and L.~Weis, eds.), Lecture Notes in Pure and Appl. Math., vol.~215,
Marcel Dekker, New York, 2001, pp.~55--65.

\bibitem{BBFKW}
R.~Broderick, Y.~Bugeaud, L.~Fishman, D.~Kleinbock and B.~Weiss,
Schmidt's game, fractals, and numbers normal to no base,
\emph{Math. Res. Lett.} \textbf{17} (2010), 307--321.
\url{https://doi.org/10.4310/MRL.2010.v17.n2.a10}.

\bibitem{CST}
R.~Chill, D.~Seifert and Y.~Tomilov,
Semi-uniform stability of operator semigroups and energy decay of damped waves,
\emph{Philos. Trans. Roy. Soc. A} \textbf{378} (2020), 20190614.
\url{https://doi.org/10.1098/rsta.2019.0614}.

\bibitem{deMathan}
B.~de Mathan,
Numbers contravening a condition in density modulo 1,
\emph{Acta Math. Acad. Sci. Hungar.} \textbf{36} (1980), 237--241.
\url{https://doi.org/10.1007/BF01898138}.

\bibitem{Drissi}
D.~Drissi,
On a theorem of Gelfand and its local generalizations,
\emph{Studia Math.} \textbf{123} (1997), 185--194.
\url{https://doi.org/10.4064/sm-123-2-185-194}.

\bibitem{EN}
K.-J.~Engel and R.~Nagel,
\emph{One-Parameter Semigroups for Linear Evolution Equations},
Graduate Texts in Mathematics, vol.~194, Springer, New York, 2000.
\url{https://doi.org/10.1007/b97696}.

\bibitem{Gearhart}
L.~Gearhart,
Spectral theory for contraction semigroups on Hilbert space,
\emph{Trans. Amer. Math. Soc.} \textbf{236} (1978), 385--394.
\url{https://doi.org/10.2307/1997792}.

\bibitem{Gelfand}
I.~Gelfand,
Zur Theorie der Charaktere der Abelschen topologischen Gruppen,
\emph{Rec. Math. [Mat. Sbornik] N.S.} \textbf{9(51)} (1941), 49--50.

\bibitem{GVW}
G.~Greiner, J.~Voigt and M.~Wolff,
On the spectral bound of the generator of semigroups of positive operators,
\emph{J. Operator Theory} \textbf{5} (1981), 245--256.
\url{https://jot.theta.ro/jot/archive/1981-005-002/1981-005-002-006.pdf}.

\bibitem{Herbst82}
I.~W.~Herbst,
Contraction semigroups and the spectrum of $A_1\otimes I+I\otimes A_2$,
\emph{J. Operator Theory} \textbf{7} (1982), 61--78.

\bibitem{Herbst}
I.~Herbst,
The spectrum of Hilbert space semigroups,
\emph{J. Operator Theory} \textbf{10} (1983), 87--94.

\bibitem{KT}
H.~Koch and D.~Tataru,
On the spectrum of hyperbolic semigroups,
\emph{Comm. Partial Differential Equations} \textbf{20} (1995), 901--937.
\url{https://doi.org/10.1080/03605309508821119}.

\bibitem{LMS}
Y.~Latushkin and S.~Montgomery-Smith,
Lyapunov theorems for Banach spaces,
\emph{Bull. Amer. Math. Soc. (N.S.)} \textbf{31} (1994), 44--49.
\url{https://doi.org/10.1090/S0273-0979-1994-00495-1}.

\bibitem{LR}
Y.~Latushkin and F.~R\"abiger,
Operator valued Fourier multipliers and stability of strongly continuous semigroups,
\emph{Integral Equations Operator Theory} \textbf{51} (2005), 375--394.
\url{https://doi.org/10.1007/s00020-004-1349-x}.

\bibitem{NP}
R.~Nagel and J.~Poland,
The critical spectrum of a strongly continuous semigroup,
\emph{Adv. Math.} \textbf{152} (2000), 120--133.
\url{https://doi.org/10.1006/aima.1998.1893}.

\bibitem{Pollington}
A.~D.~Pollington,
On the density of sequence $\{n_k\xi\}$,
\emph{Illinois J. Math.} \textbf{23} (1979), 511--515.
\url{https://doi.org/10.1215/ijm/1256047933}.

\bibitem{Pruss}
J.~Pr\"uss,
On the spectrum of $C_0$-semigroups,
\emph{Trans. Amer. Math. Soc.} \textbf{284} (1984), 847--857.
\url{https://doi.org/10.1090/S0002-9947-1984-0743749-9}.

\bibitem{Wrobel}
V.~Wrobel,
Stability and spectra of $C_0$-semigroups,
\emph{Math. Ann.} \textbf{285} (1989), 201--219.
\url{https://doi.org/10.1007/BF01443514}.

\bibitem{Zabczyk}
J.~Zabczyk,
A note on $C_0$-semigroups,
\emph{Bull. Acad. Polon. Sci. S\'er. Sci. Math. Astronom. Phys.} \textbf{23} (1975), 895--898.

\end{thebibliography}
\end{document}